\documentclass[11pt]{amsart}
\usepackage{amsmath}
\usepackage{extpfeil}
\usepackage{amsfonts}
\usepackage[mathscr]{euscript}
\usepackage{amsthm}
\usepackage{amssymb}
\usepackage{float}
\usepackage[english]{babel}
\usepackage[utf8]{inputenc}
\usepackage[T1]{fontenc}
\usepackage{tikzsymbols}
\usepackage{comment}
\usepackage[all]{xy}
\usepackage{color}
\usepackage{comment}

\usepackage{scalerel}[2014/03/10]
\usepackage{stackengine}

\usepackage{blindtext}
\usepackage{hyperref}
\usepackage{tikz-cd}
\usepackage{tikz}
\usepackage{tikz-cd}
\usepackage{graphicx}
\usepackage{tikz-cd}

\theoremstyle{definition}     

\newtheorem{defi}{Definition}[section]
\newtheorem{remark}[defi]{Remark}
\newtheorem{notation}[defi]{Notation}

\newtheorem{definition}[defi]{Definition}
\theoremstyle{plain}

\newtheorem{acks}[defi]{Acknowledgment}

\newtheorem{theorem}[defi]{Theorem}
\newtheorem{corollary}[defi]{Corollary}
\newtheorem{lemma}[defi]{Lemma}
\newtheorem{proposition}[defi]{Proposition}

\usepackage[
  margin=1.1in
]{geometry}

\input xy
\xyoption{all}

\title{A purity theorem for normal schemes}
\author{Marco Antei}
\author{Jorge A. Esquivel A.}

\newcommand{\depth}{\text{depth}}
\newcommand{\codim}{\text{codim}}
\newcommand{\Refl}{\text{Refl}}

\begin{document}

\maketitle
\begin{abstract}

The classical Zariski–Nagata purity theorem asserts that, for a regular scheme $X$ and a big open subscheme $U\subseteq X$, the induced homomorphism $\pi_1^{\mathrm{\acute et}}(U,x)\to\pi_1^{\mathrm{\acute et}}(X,x)$ is an isomorphism. Analogous purity results for Nori's fundamental group scheme were established by Nori over fields and by Moret-Bailly over more general bases. These results fail in general when regularity is weakened to normality, as illustrated by the projective cone over an elliptic curve. In this paper, we introduce finite reflexive torsors and construct a new profinite fundamental group scheme $\pi^{\mathrm{RN}}(X,x)$ for which a purity theorem holds on normal schemes, under suitable hypotheses. Over an algebraically closed field, we also provide a Tannakian description of $\pi^{\mathrm{RN}}(X,x)$ in terms of essentially finite reflexive sheaves.

\end{abstract}

    
    \tableofcontents

\section{Introduction}

Nori, in his PhD thesis \cite{Nori76}, introduced the fundamental group scheme for a connected, reduced and complete scheme $X$ over a perfect field $k$, equipped with a $k$-rational point $x\in X(k)$. It is now known as Nori's fundamental group scheme $\pi^{N}(X,x)$. Nori associated $\pi^{N}(X,x)$ with the neutral Tannakian category of essentially finite vector bundles over $X$, thus obtaining a group scheme that, in a suitable sense, parametrizes pointed torsors under finite group schemes. This construction was subsequently extended to connected and reduced $k$-schemes in \cite{Nori82}. To this end, it was shown that the category of pointed finite torsors over $X$ is cofiltered. Subsequent work has generalized these results, for instance to schemes over a Dedekind scheme \cite{AEG20}. Related developments include the work of Biswas, Parameswaran and Subramanian \cite{BPS06} and Langer \cite{Lan11,Lan12}, concerning the notion of the $S$-fundamental group scheme $\pi^{S}(X,x)$.

In this article, we focus on constructing a full subcategory of coherent sheaves, with the aim of generalizing results concerning vector bundles. Our main objects are reflexive sheaves, namely coherent sheaves $\mathcal F$ for which the natural morphism $\mathcal F\to\mathcal F^{\vee\vee}$ is an isomorphism. These generalize vector bundles while retaining useful properties. For example, under suitable conditions on $X$, restriction to a big open subset $U\subseteq X$ induces an equivalence between the categories of reflexive sheaves on $X$ and on $U$. This allows us to introduce a new construction in a more general setting, in particular when $X$ is an integral projective scheme over an algebraically closed field $k$, satisfying conditions $G_1$ and $S_2$.

The main goal of \S~\ref{sezGROUPnew} is to prove that the category $\operatorname{BS}(X,x)$ of reflexive big-semistable sheaves is a neutral Tannakian category, using mainly the results obtained in \S~\ref{sez:Preliminaries} and in \cite{H80,H94}. One of the first properties of this category is that the classical category $NS(X)$ of Nori-semistable vector bundles is a full subcategory of it. Moreover, we obtain an affine $k$-group scheme, denoted by $\pi^\mathrm{R}(X,x)$, and show that it is the projective limit of algebraic $k$-group schemes. Afterwards, in \S~\ref{sez:EssFin}, following Weil's definition, we introduce the notion of a Weil-finite reflexive sheaf. Similarly, we define the category $\operatorname{ER}(X,x)$ of essentially finite reflexive sheaves, which is the filtered union of the Tannakian subcategories generated by Weil-finite reflexive sheaves. Its associated group scheme $\pi^\mathrm{RN}(X,x)$ is profinite.

In \S~\ref{sez:Purity}, we prove a new purity theorem for integral
projective schemes satisfying $G_1$ and $S_2$. This theorem establishes an equivalence between the corresponding categories of sheaves over $X$ and over a big open subset $U\subseteq X$. More precisely, we consider the categories $\operatorname{BS}(X,x)$ and $\operatorname{ER}(X,x)$. As a result, we obtain isomorphisms between their corresponding group schemes.

In \S~\ref{sez:Unive}, we introduce the reflexive fiber product, in analogy with our reflexive tensor product. This allows us to define finite reflexive torsors and pro-reflexive torsors, which will be used throughout the remainder of the paper. Furthermore, following Nori's ideas, we construct a universal pro-reflexive torsor under the action of the $k$-group scheme $\pi^\mathrm{RN}(X,x)$. By construction, this universal torsor is a projective limit of finite reflexive torsors.

Section~\ref{sezPurityField02} is devoted to the category of pointed finite reflexive torsors, with the aim of constructing the reflexive fundamental group scheme and its universal pro-reflexive torsor for more general schemes $X$, namely integral Noetherian schemes satisfying $G_1$ and $S_2$ over an arbitrary field. These constructions are compatible with those of the previous sections. In particular, the resulting fundamental group scheme is canonically isomorphic to the one obtained in \S~\ref{sez:EssFin}, whenever the hypotheses of the latter are satisfied. Moreover, we establish a purity theorem in a slightly more general setting.

In \S~\ref{sezPurityDedekind}, we extend these results to schemes $X$ over a Dedekind scheme, without requiring the base to be an algebraically closed field. We show that, under suitable hypotheses, the category of pointed finite reflexive torsors over $X$ is cofiltered. For this purpose, we follow the ideas and results presented in \cite{AEG20}. We conclude the section by establishing the corresponding purity theorem.

Finally, in \S~\ref{sez:Cone}, we focus on a concrete example to which the theory and purity theorems developed in this paper can be applied. For a cone over an elliptic curve, we examine how Nori's fundamental group scheme, the étale fundamental group and the $S$-fundamental group scheme behave when the vertex is removed. In contrast, for our new fundamental group scheme, we obtain the desired isomorphism. Furthermore, we deduce the existence of a nontrivial finite reflexive torsor over the cone.

\begin{acks}
    Jorge Arturo Esquivel Araya was funded by the  Math+ project EF 1-16 Quiver representations in big data and machine learning.\footnote{\url{https://mathplus.de/research-2/emerging-fields/ef1-extracting-dynamical-lawsfrom-complex-data/ef1-16/}}
\end{acks}

\section{Preliminaries}\label{sez:Preliminaries}
Throughout the paper, by a \emph{big open} of a Noetherian scheme $X$ we mean an open subscheme $U\subset X$ such that the closed complement $C:=X\setminus U$ has codimension at least $2$ in $X$ (briefly: $\codim_X(C)\geq 2$). Thus a curve has no proper big opens, while for a $2$-dimensional scheme the complement of a big open is at most a finite set of closed points. In this section we collect some properties of big opens that will be used later. The main reference is \cite{H94}.

\begin{definition}
A local Noetherian ring $(A,\mathfrak{m},k)$,of dimension $n$, is a Gorenstein local ring if 
$$Ext^{i}_{A}(k,A)=\left\{\begin{array}{c c c}
     0,&for &  i< n\\
     k,&for &  i=n
\end{array} \right. $$
\end{definition}

\begin{definition}
A Noetherian scheme $X$ satisfies the condition $G_{r}$, \emph{Gorenstein in codimension $\leq r$},  if every local ring $\mathcal{O}_{X_x}$ of dimension $\leq r$ is a Gorenstein local ring. We say that $X$ satisfies condition $G_{r}$ if $\mathcal{O}_{X}$ does.
\end{definition}

\begin{definition}
A coherent sheaf $\mathcal{F}$ over a Noetherian scheme $X$ satisfies condition $S_{r}$, if for every point $x\in X$, $\depth \mathcal{F}_{x}\geq min(r, \dim \mathcal{O}_{X_x})$. We say that $X$ satisfies condition $S_{r}$ if $\mathcal{O}_{X}$ does.
\end{definition}

 We recall that a sheaf $\mathcal{F}$ over $X$ is reflexive if the map $\alpha\colon \mathcal{F}\rightarrow \mathcal{F}^{\vee \vee}$ is an isomorphism, where $\mathcal{F}^{\vee}:=\mathcal{H}om(\mathcal{F},\mathcal{O}_X)$ defines the dual sheaf. If we add additional conditions on $X$, we obtain interesting equivalences for the reflexivity. For example, we have the following interesting cases: 
 \begin{enumerate}
     \item when $X$ is a Noetherian scheme that satisfies $G_1 + S_2$, then $\mathcal{F}$ is reflexive if and only if it satisfies $S_2$ (cf. \cite[Theorem 1.9]{H94}).
     \item when $X$ satisfies $G_0 + S_1$, then $\mathcal{F}$ is reflexive if and only if $\mathcal{F}$ is a second syzygy sheaf. 
 \end{enumerate} 
 The latter implies the following

\begin{corollary}\label{corRefShea}
Let $X$ be a Noetherian scheme satisfying $G_0 + S_1$. Then the dual of any coherent sheaf is reflexive.
\end{corollary}

The following fundamental results are respectively \cite[Proposition 1.11, Theorem 1.12]{H94}. 

\begin{proposition}\label{preHART1.11}
    Let $X$ be a Noetherian scheme satisfying $G_1 + S_2$, and let $\mathcal{F}$ be a coherent reflexive sheaf of $O_X$-modules. Then for each open subset $U\subset X$ and for each subset $Y\subset U$, closed in $U$, of codimension $\geq 2$, the restriction map $\mathcal{F}(U) \rightarrow \mathcal{F}(U\setminus Y)$ is bijective.
\end{proposition}

The bijection $\mathcal{F}(U) \rightarrow \mathcal{F}(U\setminus Y)$ provided by Proposition \ref{preHART1.11} is the key ingredient to prove the following 

\begin{theorem}\label{teoHART}
    Let $X$ be a Noetherian scheme satisfying $G_1 + S_2$ and let $Y\subset X$ be a closed subset of codimension $\geq 2$. If we denote by $j\colon X\setminus Y \rightarrow X $ the inclusion map, then the restriction $$j^*:\Refl(X)\to\Refl(X\setminus Y)$$ is an equivalence of categories and the direct image $j_*:\Refl(X\setminus Y)\to\Refl(X)$ provides a quasi-inverse.
\end{theorem}

\begin{notation}
Throughout the whole section $X$ will be a Noetherian scheme that satisfies $G_1 + S_2$. 
\end{notation}

\begin{proposition}\label{propCOKE}
Let $\varphi:\mathcal{F}\to \mathcal{H}$ be a morphism between reflexive sheaves over $X$. Then $\ker(\varphi)$ is reflexive too.  
\end{proposition}
\begin{proof}
Set $K:=\ker(\varphi)$ and $I:=\operatorname{im}(\varphi)$. We have an exact sequence
\[
0\to K\to \mathcal F\to I\to 0.
\]
Since $\mathcal F$ is reflexive, it satisfies $S_2$. Since $\mathcal H$ is reflexive, it also satisfies $S_2$, hence $S_1$. As $I$ is a subsheaf of $\mathcal H$, it satisfies $S_1$.

We now prove that $K$ satisfies $S_2$. Let $x\in X$, and set$
A:=\mathcal O_{X,x}$, $\mathfrak m:=\mathfrak m_x$.

If $\dim A\le 1$, then $K_x$ satisfies the required condition because it is a submodule of the $S_1$ module $\mathcal F_x$. Assume therefore that $\dim A\ge 2$. Localizing the above exact sequence at $x$ and taking local cohomology gives
\[
H^0_{\mathfrak m}(I_x)\to H^1_{\mathfrak m}(K_x)\to H^1_{\mathfrak m}(\mathcal F_x).
\]
We recall that, for a finite module $M$ over a Noetherian local ring
$(A,\mathfrak m)$, one has
\[
\depth_A(M)\ge r
\quad\Longleftrightarrow\quad
H^i_{\mathfrak m}(M)=0\ \text{ for all } i<r.
\] Then since $I_x$ is $S_1$, we have $H^0_{\mathfrak m}(I_x)=0$, and since $\mathcal F_x$ is $S_2$, we have $H^1_{\mathfrak m}(\mathcal F_x)=0$. Hence $H^1_{\mathfrak m}(K_x)=0$. Together with the $S_1$ condition already observed, this shows that $K$ satisfies $S_2$.

Therefore $K$ is reflexive by \cite[Theorem 1.9]{H94}.
\end{proof}

\begin{lemma}\label{lemHom}
Let $\mathcal{F},\mathcal{G}\in \operatorname{Coh}(X)$ be reflexive sheaves. Then the sheaf $\mathcal{H}om_{\mathcal{O}_X}(\mathcal{F},\mathcal{G})$ is reflexive.
\end{lemma}
\begin{proof}
We have the following sequence of isomorphisms:
 $$\mathcal{H}om_{\mathcal{O}_X}(\mathcal{F},\mathcal{G})\simeq \mathcal{H}om_{\mathcal{O}_X}(\mathcal{F},\mathcal{G}^{\vee \vee}) \simeq \mathcal{H}om_{\mathcal{O}_X}(\mathcal{F},\mathcal{H}om_{\mathcal{O}_X}(\mathcal{G}^{\vee},\mathcal{O}_{X}))\simeq $$ $$\mathcal{H}om_{\mathcal{O}_X}(\mathcal{F}\otimes \mathcal{G}^{\vee},\mathcal{O}_{X})\simeq \left(\mathcal{F}\otimes \mathcal{G}^{\vee}\right)^{\vee} $$
 
 the third being given by  \cite[\href{https://stacks.math.columbia.edu/tag/01CN}{Lemma 01CN}]{Stack22}. The latter is reflexive, as recalled in Corollary \ref{corRefShea}, hence we are done.
\end{proof}

\section{Big-semistable reflexive sheaves}\label{sezGROUPnew}

In Definitions~\ref{defLFlocus}, \ref{DefNS} and \ref{dfCATBIG}, we keep the hypotheses as general as possible: $X$ is a reduced scheme of finite type over $k$ (hence Noetherian), satisfying $G_1+S_2$.

\begin{definition}\label{defLFlocus}
For any $\mathcal F\in \operatorname{Coh}(X)$, we define the \emph{locally free locus of $\mathcal F$} as the open subset
\[
L_{\mathcal F}:=\{x\in X \mid \mathcal F_x \text{ is locally free}\}.
\]
We denote its complement by
$D_{\mathcal F}:=X\setminus L_{\mathcal F}.$

\end{definition}
 
\begin{remark}\label{remLFlocus2}
If $X$ is integral and normal and $\mathcal F$ is reflexive, then
\[
\codim_X D_{\mathcal F}\geq 2,
\]
see \cite[\href{https://stacks.math.columbia.edu/tag/0AY6}{Lemma 0AY6}]{Stack22}. In particular, $L_{\mathcal F}$ is a big open of $X$.
\end{remark}

We now introduce a new family of sheaves that will be used throughout the paper.

\begin{definition}\label{DefNS}
Let $\mathcal F\in \operatorname{Coh}(X)$ and let $x\in X(k)$. We say that $\mathcal F$ is \emph{big-semistable over $x$} (or simply \emph{big-semistable}, when the point is clear from the context) if there exists a big open immersion $u:U\hookrightarrow X$ with $ x\in U\subseteq L_{\mathcal F}$ such that, for every smooth projective connected curve $C$ over $k$ and every morphism $f:C\to U$, the pullback $ f^*(u^*\mathcal F)$
is semistable of degree $0$.
\end{definition}

\begin{remark}
Recall that a locally free sheaf $\mathcal F$ on $X$ is said to be Nori-semistable if, for every smooth projective connected curve $C$ over $k$ and every morphism $f:C\to X$, the pullback $f^*\mathcal F$ is semistable of degree $0$. Therefore, once a point $x\in X(k)$ is fixed, every Nori-semistable vector bundle on $X$ is big-semistable over $x$ in the sense of Definition~\ref{DefNS}. However, a locally free big-semistable sheaf need not be Nori-semistable.
\end{remark}

\begin{definition}\label{dfCATBIG}
For a fixed point $x\in X(k)$, we denote by $\operatorname{BS}(X,x)$ the full subcategory of $\operatorname{Coh}(X)$ whose objects are the coherent reflexive sheaves that are big-semistable over $x$:
\[
\operatorname{BS}(X,x):=
\left\{
\mathcal F\in \operatorname{Coh}(X)
\ \middle|\
\mathcal F\simeq\mathcal F^{\vee\vee}
\text{ and }
\mathcal F \text{ is big-semistable over }x
\right\}.
\]
\end{definition}

For every $x\in X(k)$, the category $NS(X)$ of Nori-semistable vector bundles on $X$ is a full subcategory of $\operatorname{BS}(X,x)$; in particular, it contains the essentially finite vector bundles. We will show that this inclusion may be strict, see for instance \S~\ref{sez:Cone}.

\begin{notation}
For $\mathcal F,\mathcal G\in \operatorname{BS}(X,x)$ we define their \emph{reflexive tensor product} by
\[
\mathcal F\widehat\otimes \mathcal G
:=
(\mathcal F\otimes_{\mathcal O_X}\mathcal G)^{\vee\vee}.
\]
The dual of $\mathcal F$ is
\[
\mathcal F^\vee:=\mathcal H om_{\mathcal O_X}(\mathcal F,\mathcal O_X).
\]
Whenever kernels, cokernels, images and coimages are mentioned in $\operatorname{BS}(X,x)$, they are meant in the categorical sense inside $\operatorname{BS}(X,x)$.
\end{notation}
 
\begin{theorem}\label{teoTANNAKA}
Let $X$ be an integral projective scheme over an algebraically closed field $k$ with a given $k$-rational point $x\in X(k)$, satisfying conditions $G_1$ and $S_2$. Then the category $\operatorname{BS}(X,x)$, endowed with the reflexive tensor product $\widehat\otimes$, the unit object $\mathcal O_X$, and the fiber functor $x^*$, is a neutral Tannakian category over $k$.
\end{theorem}

\begin{remark}
Since $\operatorname{BS}(X,x)$ is a full subcategory of $\operatorname{Coh}(X)$, its morphisms are the usual morphisms of coherent sheaves. However, kernels, cokernels, images and coimages in $\operatorname{BS}(X,x)$ are categorical constructions inside $\operatorname{BS}(X,x)$ and need not coincide with the corresponding objects computed in $\operatorname{Coh}(X)$.
\end{remark}

Assuming Theorem~\ref{teoTANNAKA}, we obtain the following group scheme by Tannakian duality.

\begin{definition}\label{defTANNA}
We denote by $\pi^R(X,x)$ the affine $k$-group scheme associated to $\operatorname{BS}(X,x)$ by Tannakian duality.
\end{definition} 

Below we recall the meaning of the Tannakian subcategory generated by a set of objects.

\begin{definition}\label{defGenerated}
Let $\mathcal C$ be a Tannakian category, and let
$S\subseteq \operatorname{Obj}(\mathcal C)$ be a set of objects. We define
\[
S_1:=
S\cup S^\vee\cup\{\mathbf 1\},
\qquad
S^\vee:=\{Y^\vee\mid Y\in S\},
\]
where $\mathbf 1$ denotes the unit object of $\mathcal C$. We then define $S_2$ as the set of all objects of the form
\[
Y_1\otimes Y_2\otimes\cdots\otimes Y_m,
\]
where $m\geq 1$ and $Y_i\in S_1$ for every $i=1,\ldots,m$.

The \emph{Tannakian subcategory of $\mathcal C$ generated by $S$} is the full subcategory $\mathcal C(S)$ of $\mathcal C$ whose objects are those objects $Y$ for which there exist objects $P_1,\ldots,P_n\in S_2$ and subobjects
\[
V_1\subseteq V_2\subseteq \bigoplus_{i=1}^n P_i
\qquad \text{such that}
\qquad
Y\simeq V_2/V_1.
\]
\end{definition}

\begin{notation}\label{notGENER}
In order to make our notation consistent with Nori's notation, for every object
$\mathcal F\in \operatorname{BS}(X,x)$ we set
\[
\operatorname{BS}(X,\{\mathcal F\},x)
:=
\operatorname{BS}(X,x)(\{\mathcal F\}),
\]
that is, the Tannakian subcategory of $\operatorname{BS}(X,x)$ generated by the single object $\mathcal F$. In general, for a finite subset $S\subseteq \operatorname{Obj}(\operatorname{BS}(X,x))$,
we denote by
\[
\operatorname{BS}(X,S,x)
\]
the Tannakian subcategory of $\operatorname{BS}(X,x)$ generated by $S$. 
\end{notation}

The category $\operatorname{BS}(X,x)$ is the direct limit of these Tannakian subcategories:
\[
\operatorname{BS}(X,x)
\simeq
\varinjlim_{S}
\operatorname{BS}(X,S,x),
\]
where $S$ runs through the finite subsets of
$\operatorname{Obj}(\operatorname{BS}(X,x))$, ordered by inclusion.

Consequently, by Tannakian duality, the affine group scheme $\pi^R(X,x)$ is the projective limit of the algebraic affine group schemes $G_S$ associated to the Tannakian subcategories
\[
\operatorname{BS}(X,S,x)\simeq \operatorname{Rep}_k(G_S).
\]
Equivalently, one may take the direct limit over the subcategories generated by single objects:
\[
\operatorname{BS}(X,x)
\simeq
\varinjlim_{\mathcal F}
\operatorname{BS}(X,\{\mathcal F\},x),
\]
where the indexing is given by inclusion of the generated subcategories.

\subsection{Proof of Theorem~\ref{teoTANNAKA}}

\begin{lemma}\label{lemTANNAKA}
Fix a point $x\in X(k)$, and let $U\subseteq X$ be a connected big open such that $x\in U$. Then the category $\operatorname{NS}(U)$ of Nori-semistable vector bundles on $U$, endowed with the usual tensor product $\otimes_{\mathcal O_U}$, the unit object $\mathcal O_U$, and the fiber functor $x^*$, is a neutral Tannakian category over $k$. In particular, if $\mathcal F\in \operatorname{BS}(X,x)$, then there exists a big open $U'\subseteq X$ such that $\mathcal F_{U'}$ is Nori-semistable.
\end{lemma}

\begin{proof}
Since $X$ is projective and $U\subseteq X$ is a connected big open, \cite[Lemma 7.3]{BHD21} implies that $U$ is CPC, i.e. connected by proper chains in the sense of \cite[Definition 7.1]{BHD21}. Therefore \cite[Theorem 7.8]{BHD21} applies and shows that $\operatorname{NS}(U)$ is a neutral Tannakian category over $k$. The last assertion follows directly from the definition of big-semistability.
\end{proof}

\begin{lemma}\label{lemTANNAKA2} The category $\operatorname{BS}(X,x)$, endowed with the reflexive tensor product \[ \mathcal F\widehat\otimes\mathcal G := (\mathcal F\otimes_{\mathcal O_X}\mathcal G)^{\vee\vee}, \] the unit object $\mathcal O_X$, and the fiber functor $x^*$, is a rigid tensor category. \end{lemma}
\begin{proof} We first show that $\operatorname{BS}(X,x)$ is stable under $\widehat\otimes$. \\ 
Let $\mathcal F,\mathcal G\in \operatorname{BS}(X,x)$. Since $\mathcal F,\mathcal G\in \operatorname{BS}(X,x)$, there exist big open immersions
$U_{\mathcal F}\hookrightarrow X
$, $
U_{\mathcal G}\hookrightarrow X,
$ with $
x\in U_{\mathcal F}\subseteq L_{\mathcal F}$ and $
x\in U_{\mathcal G}\subseteq L_{\mathcal G}$,
such that $\mathcal F_{U_{\mathcal F}}$ and $\mathcal G_{U_{\mathcal G}}$ are Nori-semistable vector bundles. Set $
U:=U_{\mathcal F}\cap U_{\mathcal G}.$
Then $U$ is again a big open of $X$, contains $x$, and satisfies $
U\subseteq L_{\mathcal F}\cap L_{\mathcal G}
$.
Moreover, $\mathcal F_U$ and $\mathcal G_U$ are Nori-semistable vector bundles on $U$. Hence $ \mathcal F_U\otimes_{\mathcal O_U}\mathcal G_U $ is again Nori-semistable. Furthermore, $ (\mathcal F\widehat\otimes\mathcal G)_U \simeq \mathcal F_U\otimes_{\mathcal O_U}\mathcal G_U$,  because $\mathcal F_U$ and $\mathcal G_U$ are locally free. Since $\mathcal F\widehat\otimes\mathcal G$ is reflexive by definition, it follows that $\mathcal F\widehat\otimes\mathcal G\in \operatorname{BS}(X,x)$. 

The sheaf $\mathcal O_X$ is the unit object, since for every $\mathcal F\in \operatorname{BS}(X,x)$ we have \[ \mathcal O_X\widehat\otimes \mathcal F = (\mathcal O_X\otimes_{\mathcal O_X}\mathcal F)^{\vee\vee} \simeq \mathcal F^{\vee\vee} \simeq \mathcal F. \] The commutativity constraint is obtained by reflexive extension from a big open. Indeed, if $U$ is a big open on which $\mathcal F$ and $\mathcal G$ are locally free, then \[ (\mathcal F\widehat\otimes\mathcal G)_U \simeq \mathcal F_U\otimes_{\mathcal O_U}\mathcal G_U \simeq \mathcal G_U\otimes_{\mathcal O_U}\mathcal F_U \simeq (\mathcal G\widehat\otimes\mathcal F)_U. \] Both sides are reflexive sheaves on $X$, hence this isomorphism extends uniquely to an isomorphism \[ \mathcal F\widehat\otimes\mathcal G \simeq \mathcal G\widehat\otimes\mathcal F. \] The associativity constraint is obtained in the same way from the usual associativity constraint for vector bundles on a common big open. The coherence axioms follow because they hold on this big open and restriction to a big open is fully faithful on reflexive sheaves. It remains to prove rigidity. Let $\mathcal F\in \operatorname{BS}(X,x)$. We claim that the dual object is \[ \mathcal F^\vee:=\mathcal H om_{\mathcal O_X}(\mathcal F,\mathcal O_X). \] By Lemma~\ref{lemHom}, the sheaf $\mathcal F^\vee$ is reflexive. Moreover, if $U$ is a big open such that $\mathcal F_U$ is Nori-semistable, then \[ (\mathcal F^\vee)_U\simeq(\mathcal F_U)^\vee, \] and $(\mathcal F_U)^\vee$ is again Nori-semistable. Hence $\mathcal F^\vee\in \operatorname{BS}(X,x)$.
By definition, it is clear that for every object $\mathcal{F}\in \operatorname{BS}(X,x)$, $\mathcal{F}^{\vee\vee}$ are in $\operatorname{BS}(X,x)$. 

Let $\mathcal{F} , \mathcal{G} \in \operatorname{BS}(X,x)$. Take a common big open $U\subset X$ containing $x$, such that $\mathcal{F}_U$ and $\mathcal{G}_U$ are Nori-semistable vector bundles on $U$. 
Since $NS(U)$ is a rigid category, $$\mathcal{H} om_{\mathcal{O}_{X}} (\mathcal{F}, \mathcal{G})_U \simeq \mathcal{H} om_{\mathcal{O}_{U}}(\mathcal{F}_U, \mathcal{G}_U)$$ is a Nori-semistable vector bundle on $U$. By Lemma \ref{lemHom}, $\mathcal{H}om(\mathcal{F},\mathcal{G})$ is a reflexive sheaf on $X$. Therefore $\mathcal{H} om_{\mathcal{O}_{X}} (\mathcal{F}, \mathcal{G})$ belongs to $\operatorname{BS}(X,x)$.\\
Let $\mathcal{F}^1, \mathcal{G}^1 , \mathcal{F}^2, \mathcal{G}^2 \in \operatorname{BS}(X,x)$. Choose a common big open $u\colon U \hookrightarrow X$, such that $\mathcal{F}_1, \mathcal{G}_1 , \mathcal{F}_2$ and $\mathcal{G}_2$ are Nori-semistables vector bundles. 
If we restrict to $U$, we have the following isomorphisms
    \[
    \mathcal{H} om_{\mathcal{O}_{X}}(\mathcal{F}^1\widehat{\otimes} \mathcal{F}^2,\mathcal{G}^1\widehat{\otimes} \mathcal{G}^2)_{U}\simeq \mathcal{H} om_{\mathcal{O}_{U}}([\mathcal{F}^1\widehat{\otimes} \mathcal{F}^2]_U,[\mathcal{G}^1\widehat{\otimes} \mathcal{G}^2]_U)
    \simeq \mathcal{H} om_{\mathcal{O}_{U}}(\mathcal{F}^1_U \otimes \mathcal{F}^2_U,\mathcal{G}^1\otimes \mathcal{G}^2_{U})\] 
    \[
    \simeq \mathcal{H} om_{\mathcal{O}_{U}}(\mathcal{F}^1_{U},\mathcal{G}^1_{U})\otimes_{\mathcal{O}_U} \mathcal{H} om_{\mathcal{O}_{U}}(\mathcal{F}^2_{U},\mathcal{G}^2_{U})\simeq [\mathcal{H} om_{\mathcal{O}_{X}}(\mathcal{F}^1,\mathcal{G}^1)\otimes \mathcal{H} om_{\mathcal{O}_{X}}(\mathcal{F}^2,\mathcal{G}^2)]_U
    \]
    \[
    \simeq \left([\mathcal{H} om_{\mathcal{O}_{X}}(\mathcal{F}^1,\mathcal{G}^1)\otimes \mathcal{H} om_{\mathcal{O}_{X}}(\mathcal{F}^2,\mathcal{G}^2)]_U\right)^{\vee\vee}\simeq [\mathcal{H} om_{\mathcal{O}_{X}}(\mathcal{F}^1,\mathcal{G}^1)\widehat{\otimes} \mathcal{H} om_{\mathcal{O}_{X}}(\mathcal{F}^2,\mathcal{G}^2)]_U
    \]
By Theorem \ref{teoHART}, the isomorphism extends uniquely to a isomorphism
\[
\mathcal{H} om_{\mathcal{O}_{X}}(\mathcal{F}^1\widehat{\otimes} \mathcal{F}^2,\mathcal{G}^1\widehat{\otimes} \mathcal{G}^2) \simeq \mathcal{H} om_{\mathcal{O}_{X}}(\mathcal{F}^1,\mathcal{G}^1)\widehat{\otimes} \mathcal{H} om_{\mathcal{O}_{X}}(\mathcal{F}^2,\mathcal{G}^2)
\]

\end{proof}
\begin{lemma}\label{lemTANNAKA3}
The category $\operatorname{BS}(X,x)$ defined in \S~\ref{sezGROUPnew} is abelian.
\end{lemma}

\begin{proof}
We first observe that $\operatorname{BS}(X,x)$ is additive. Since it is a full
subcategory of $\operatorname{Coh}(X)$, its Hom-sets are abelian groups and the
composition is bilinear. The zero object is $\mathcal O_X^{\oplus 0}$.\\ Let
$\mathcal F,\mathcal G\in \operatorname{BS}(X,x)$. Then $ (\mathcal F\oplus\mathcal G)^\vee
=
\mathcal H om_{\mathcal O_X}(\mathcal F\oplus\mathcal G,\mathcal O_X)
\simeq
\mathcal F^\vee\oplus\mathcal G^\vee$, 
and therefore
\[
(\mathcal F\oplus\mathcal G)^{\vee\vee}
\simeq
\mathcal F^{\vee\vee}\oplus\mathcal G^{\vee\vee}
\simeq
\mathcal F\oplus\mathcal G.
\]
Thus $\mathcal F\oplus\mathcal G$ is reflexive.

Now choose a common big open $U\subset X$ containing $x$ such that
$\mathcal F_U$ and $\mathcal G_U$ are Nori-semistable vector bundles. Then $(\mathcal F\oplus\mathcal G)_U
\simeq
\mathcal F_U\oplus\mathcal G_U$.
Since the direct sum of semistable vector bundles of degree $0$ on a smooth
projective connected curve is again semistable of degree $0$, the sheaf
$\mathcal F_U\oplus\mathcal G_U$ is Nori-semistable. Therefore
$\mathcal F\oplus\mathcal G\in \operatorname{BS}(X,x)$.

Let $
\varphi:\mathcal F\longrightarrow \mathcal G$ 
be a morphism in $\operatorname{BS}(X,x)$.

We set
\[
\mathcal K:=\ker_{\operatorname{Coh}(X)}(\varphi).
\]
By Proposition~\ref{propCOKE}, the sheaf $\mathcal K$ is reflexive. Choose a big open $
u:U\hookrightarrow X$ 
with $x\in U$ such that $\mathcal F_U$ and $\mathcal G_U$ are Nori-semistable
vector bundles. Since $\operatorname{NS}(U)$ is abelian by Lemma~\ref{lemTANNAKA},
the kernel of $
\varphi_U:\mathcal F_U\to\mathcal G_U
$ is again a Nori-semistable vector bundle. Since restriction is exact, we have
\[
\mathcal K_U\simeq \ker(\varphi_U).
\]
Therefore $\mathcal K\in \operatorname{BS}(X,x)$. Since $\operatorname{BS}(X,x)$ is a full subcategory of $\operatorname{Coh}(X)$ and $\mathcal K$ is the kernel of $\varphi$ in $\operatorname{Coh}(X)$, it is also the kernel of $\varphi$ in $\operatorname{BS}(X,x)$.

We now construct the cokernel in $\operatorname{BS}(X,x)$. Choose again a big
open $u:U\hookrightarrow X$ with $x\in U$ such that $\mathcal F_U$ and
$\mathcal G_U$ are Nori-semistable vector bundles. Since $\operatorname{NS}(U)$
is abelian, the cokernel $
Q_U:=\operatorname{coker}(\varphi_U)
$ is a Nori-semistable vector bundle on $U$. We set
\[
Q:=u_*Q_U.
\]
By Theorem~\ref{teoHART}, the sheaf $Q$ is reflexive, and since $Q_U$ is
Nori-semistable, we have $Q\in \operatorname{BS}(X,x)$.

Let $ q_U:\mathcal G_U\to Q_U$ 
be the quotient morphism. Since $\mathcal G$ and $Q$ are reflexive and
restriction to $U$ is fully faithful on reflexive sheaves, $q_U$ extends uniquely to a morphism
\[
q:\mathcal G\to Q.
\]
Clearly $q\circ\varphi=0$, because this equality holds after restriction to
$U$.

We claim that $q$ is the cokernel of $\varphi$ in $\operatorname{BS}(X,x)$. Let
$\mathcal A\in \operatorname{BS}(X,x)$ and let $
h:\mathcal G\to\mathcal A$ 
be a morphism such that $h\circ\varphi=0$. Choose a big open
$
W\subseteq U
$ 
with $x\in W$ such that $\mathcal A_W$ is Nori-semistable. Restricting to $W$,
we obtain
\[
h_W\circ\varphi_W=0.
\]
Since $
Q_W\simeq \operatorname{coker}(\varphi_W),
$
there exists a unique morphism $
\overline h_W:Q_W\to \mathcal A_W
$ such that
\[\overline h_W\circ q_W=h_W.\]
Since $Q$ and $\mathcal A$ are reflexive and $W$ is a big open, the full
faithfulness in Theorem~\ref{teoHART} gives a unique morphism
\[
\overline h:Q\to\mathcal A
\]
whose restriction to $W$ is $\overline h_W$. Again by full faithfulness, the
identity $
\overline h\circ q=h$
follows from its restriction to $W$. The uniqueness of $\overline h$ follows in
the same way. Hence $q:\mathcal G\to Q$ is the categorical cokernel of
$\varphi$ in $\operatorname{BS}(X,x)$.

Thus $\operatorname{BS}(X,x)$ has kernels and cokernels.

Finally, let
\[
\operatorname{coim}(\varphi):=
\operatorname{coker}(\ker(\varphi)\to \mathcal F)
\qquad
\text{and}
\qquad
\operatorname{im}(\varphi):=
\ker(\mathcal G\to \operatorname{coker}(\varphi))
\]
be the coimage and image computed in $\operatorname{BS}(X,x)$. On a common big
open $U$ as above, their restrictions are the coimage and image of
$\varphi_U$ in the abelian category $\operatorname{NS}(U)$. Hence the canonical
morphism $
\operatorname{coim}(\varphi)\longrightarrow \operatorname{im}(\varphi)$
restricts to an isomorphism over $U$. Since both sides are reflexive sheaves on
$X$, Theorem~\ref{teoHART} implies that this morphism is an isomorphism on
$X$.

Therefore $\operatorname{BS}(X,x)$ is an abelian category.
\end{proof}

\begin{remark}\label{remBSkernelsCoh}
Let $
\varphi:\mathcal F\to\mathcal G
$
be a morphism in $\operatorname{BS}(X,x)$. With the notation and constructions used in the proof of Lemma~\ref{lemTANNAKA3}, the categorical cokernel, image and coimage in $\operatorname{BS}(X,x)$ coincide with the reflexive hulls of the corresponding objects computed in $\operatorname{Coh}(X)$. More precisely, there are canonical isomorphisms
\[
\operatorname{coker}_{\operatorname{BS}(X,x)}(\varphi)
\simeq
\left(\operatorname{coker}_{\operatorname{Coh}(X)}(\varphi)\right)^{\vee\vee}\quad
\text{and}\quad
\operatorname{im}_{\operatorname{BS}(X,x)}(\varphi)
\simeq
\left(\operatorname{im}_{\operatorname{Coh}(X)}(\varphi)\right)^{\vee\vee}.
\]
In particular, these objects do not necessarily coincide with the corresponding cokernel, image and coimage computed in $\operatorname{Coh}(X)$.
\end{remark}

\begin{proof}[Proof of Theorem~\ref{teoTANNAKA}]
By Lemmas~\ref{lemTANNAKA2} and \ref{lemTANNAKA3}, the category
$\operatorname{BS}(X,x)$ is an abelian rigid tensor category, with tensor product
$\widehat\otimes$ and unit object $\mathcal O_X$. It remains to prove that
\[
x^*:\operatorname{BS}(X,x)\to k\text{-}\operatorname{Vect}
\]
is a fiber functor, i.e. a faithful, exact, $k$-linear tensor functor.

The functor $x^*$ is well-defined, since every object of $\operatorname{BS}(X,x)$ is locally free in a neighbourhood of $x$. It is clearly $k$-linear, and its compatibility with the tensor product was proved in Lemma~\ref{lemTANNAKA2}.

Let $
\varphi:\mathcal F\to\mathcal G$ be a morphism in $\operatorname{BS}(X,x)$ such that $x^*(\varphi)=0$. Choose a big open $u:U\hookrightarrow X$ with $x\in U$ such that $\mathcal F_U$ and $\mathcal G_U$ are Nori-semistable vector bundles on $U$. By Lemma~\ref{lemTANNAKA}, the functor $x^*_U:\operatorname{NS}(U)\to k\text{-}\operatorname{Vect}$ is faithful. Since$
x^*_U(\varphi_U)=x^*(\varphi)=0$, we get $\varphi_U=0$. Since $\mathcal F$ and $\mathcal G$ are reflexive and $U$ is a big open, Theorem~\ref{teoHART} gives $\operatorname{Hom}_X(\mathcal F,\mathcal G)
\simeq
\operatorname{Hom}_U(\mathcal F_U,\mathcal G_U)$. Therefore $\varphi=0$. Hence $x^*$ is faithful.

 Let
    \[
    0\to \mathcal F'\to \mathcal F\to \mathcal F''\to 0
    \]
    be an exact sequence in $\operatorname{BS}(X,x)$. Choose a big open$    u:U\hookrightarrow X$ with $x\in U$ such that $\mathcal F'_U$, $\mathcal F_U$ and $\mathcal F''_U$ are Nori-semistable vector bundles. By the construction of kernels and cokernels in Lemma~\ref{lemTANNAKA3}, the restricted sequence
    \[
    0\to \mathcal F'_U\to \mathcal F_U\to \mathcal F''_U\to 0
    \]
    is exact in $\operatorname{NS}(U)$. Since $x^*_U$ is a fiber functor on $\operatorname{NS}(U)$ by Lemma~\ref{lemTANNAKA}, it is exact. Thus
    \[
    0\to x^*\mathcal F'\to x^*\mathcal F\to x^*\mathcal F''\to 0
    \]
    is exact in $k\text{-}\operatorname{Vect}$.

Therefore $x^*$ is a faithful, exact, $k$-linear tensor functor. Hence
$\operatorname{BS}(X,x)$ is a neutral Tannakian category over $k$.
\end{proof}

\section{Essentially finite reflexive sheaves}
\label{sez:EssFin}

As in \cite{Nori76}, we now define finite and essentially finite objects in the category $\operatorname{BS}(X,x)$. The notion of Weil-finiteness naturally comes from Weil's original idea.

\begin{definition}\label{def:FiniteRef}
Let $\mathcal F\in \operatorname{BS}(X,x)$, and let $p(t)=\sum_i a_i t^i\in \mathbb N[t]$. We set
\[
p(\mathcal F):=
\bigoplus_i
\left(\mathcal F^{\widehat\otimes i}\right)^{\oplus a_i},
\]
where $\mathcal F^{\widehat\otimes 0}:=\mathcal O_X$. We say that $\mathcal F$ is \emph{finite}, or \emph{Weil-finite}, if there exist two distinct polynomials $
p(t),q(t)\in \mathbb N[t]$ such that
\[
p(\mathcal F)\simeq q(\mathcal F).
\]
\end{definition}

\begin{definition}\label{def:EssFinRef}
Let $\mathcal F\in \operatorname{BS}(X,x)$ be a Weil-finite object. Analogously to Notation~\ref{notGENER}, we define
\[
ER(X,\{\mathcal F\},x)
:=
\operatorname{BS}(X,x)(\{\mathcal F\}),
\]
that is, the Tannakian subcategory of $\operatorname{BS}(X,x)$ generated by $\mathcal F$. 

Let $S$ be the set of all Weil-finite objects of $\operatorname{BS}(X,x)$. We define
\[
ER(X,x):=
\operatorname{BS}(X,x)(S).
\]
The objects of $ER(X,x)$ are called \emph{essentially finite reflexive sheaves}.
\end{definition}

\begin{remark}\label{rem:EssFinRef}
The category $ER(X,x)$ is the direct limit of the Tannakian subcategories generated by finite sets of Weil-finite objects:
\[
ER(X,x)
\simeq
\varinjlim_S
\operatorname{BS}(X,S,x),
\]
where $S$ runs through the finite subsets of the set of Weil-finite objects of $\operatorname{BS}(X,x)$, ordered by inclusion. Equivalently, one may take the direct limit over the subcategories generated by single Weil-finite objects:
\[
ER(X,x)
\simeq
\varinjlim_{\mathcal F}
ER(X,\{\mathcal F\},x),
\]
where $\mathcal F$ runs through the Weil-finite objects and the indexing is given by inclusion of the generated subcategories.
\end{remark}

Following \cite{BV15}, we have the following proposition. It will not be used in the remainder of the paper, but it is of independent interest.

\begin{proposition}\label{prop:EssFinite2}
Let $\mathcal F\in \operatorname{BS}(X,x)$. Then $\mathcal F$ is essentially finite if and only if there exist two Weil-finite objects
$\mathcal G,\mathcal H\in \operatorname{BS}(X,x)$ and a morphism $\psi:\mathcal G\to\mathcal H$ such that $\mathcal F\simeq \ker(\psi)$ in $\operatorname{BS}(X,x)$.
\end{proposition}

\begin{proof}
This is the analogue, in the Tannakian category $\operatorname{BS}(X,x)$, of the usual characterization of essentially finite objects due to Nori; see also \cite{BV15}. Indeed, by definition $ER(X,x)$ is the Tannakian subcategory of $\operatorname{BS}(X,x)$ generated by the Weil-finite objects. The cited result says precisely that the objects of this subcategory are exactly the kernels of morphisms between Weil-finite objects. Applying it to the Tannakian category $\operatorname{BS}(X,x)$ gives the claim.
\end{proof}

\begin{definition}\label{defRN}
Under the current assumptions, namely $X$ integral and satisfying conditions $G_1$ and $S_2$, projective over an algebraically closed field $k$, we denote by
\[
\pi^{\mathrm{RN}}(X,x)
\]
the affine $k$-group scheme associated to the Tannakian category $\operatorname{ER}(X,x)$ by Tannakian duality. We call it the \emph{$R$-Nori fundamental group scheme}, where $R$ stands for reflexive.
\end{definition}

\begin{proposition}\label{propRNprofinite}
The group scheme $\pi^{\mathrm{RN}}(X,x)$ is profinite.
\end{proposition}

\begin{proof}
By construction, $\operatorname{ER}(X,x)$ is generated, as a Tannakian subcategory of $\operatorname{BS}(X,x)$, by Weil-finite objects. Hence every object of $\operatorname{ER}(X,x)$ is essentially finite. In other words,
\[
\operatorname{ER}(X,x)
=
\mathbf{EF}(\operatorname{ER}(X,x)),
\]
where $\mathbf{EF}(\operatorname{ER}(X,x))$ denotes the full subcategory of essentially finite objects of $\operatorname{ER}(X,x)$. Therefore, by Tannakian duality and \cite[Proposition 7.12]{BHD21}, the associated group scheme
\[
\pi^{\mathrm{RN}}(X,x)
\]
is profinite.
\end{proof}

\section{A purity theorem} \label{sez:Purity} 
In this section we prove a purity theorem for integral
projective schemes satisfying $G_1$ and $S_2$,
and for the corresponding reflexive fundamental group schemes.
\begin{theorem}\label{teoPURE}
Let $X$ be an integral projective scheme over an
algebraically closed field $k$, satisfying conditions
$G_1$ and $S_2$, and let $q:U\hookrightarrow X$ be a big open immersion. Fix a point $x\in U(k)$. Then the restriction functor $q^*:\operatorname{BS}(X,x)\to \operatorname{BS}(U,x)$ is an equivalence of neutral Tannakian categories. Moreover, it induces an equivalence $q^*:\operatorname{ER}(X,x)\to \operatorname{ER}(U,x)$. Consequently, $\pi^{\mathrm{R}}(X,x)\simeq \pi^{\mathrm{R}}(U,x)$ and $\pi^{\mathrm{RN}}(X,x)\simeq \pi^{\mathrm{RN}}(U,x)$.
\end{theorem}

\begin{proof}
By Theorem~\ref{teoHART}, the restriction functor $q^*:\operatorname{Refl}(X)\to \operatorname{Refl}(U)$, $\mathcal F\mapsto \mathcal F_U:=q^*\mathcal F$, is an equivalence of categories. We prove that the restriction of this equivalence to $\operatorname{BS}(X,x)\simeq \operatorname{BS}(U,x)$ is an equivalence.

Let $\mathcal F\in \operatorname{BS}(X,x)$. Then there exists a big open $V\subseteq L_{\mathcal F}$ with $x\in V$ such that $\mathcal F_V$ is Nori-semistable. The intersection $V\cap U$ is a big open of $U$, contains $x$, and is contained in $L_{\mathcal F_U}$. Moreover, $(\mathcal F_U)_{V\cap U}\simeq \mathcal F_{V\cap U}$. Since Nori-semistability is preserved after restriction to smaller open subsets, $\mathcal F_{V\cap U}$ is Nori-semistable. Hence $\mathcal F_U\in \operatorname{BS}(U,x)$.

Conversely, let $\mathcal G\in \operatorname{BS}(U,x)$. By Theorem~\ref{teoHART}, there exists a unique reflexive sheaf $\mathcal F:=q_*\mathcal G$ on $X$ such that $\mathcal F_U\simeq \mathcal G$. Since $\mathcal G$ is big-semistable over $x$, there exists a big open $W\subseteq U$ with $x\in W\subseteq L_{\mathcal G}$ such that $\mathcal G_W$ is Nori-semistable. Since $U$ is a big open of $X$ and $W$ is a big open of $U$, the open subset $W$ is also a big open of $X$. Moreover, $W\subseteq L_{\mathcal F}$ and $\mathcal F_W\simeq \mathcal G_W$. Therefore $\mathcal F_W$ is Nori-semistable, and so $\mathcal F\in \operatorname{BS}(X,x)$. Thus $q^*$ induces an equivalence $\operatorname{BS}(X,x)\simeq \operatorname{BS}(U,x)$.

This equivalence is compatible with the fiber functors at $x$ and with the reflexive tensor products. Indeed, for every $\mathcal F,\mathcal G\in \operatorname{BS}(X,x)$, one has
\[
q^*(\mathcal F\widehat\otimes \mathcal G)
=q^*\left((\mathcal F\otimes_{\mathcal O_X}\mathcal G)^{\vee\vee}\right)
\simeq \left(\mathcal F_U\otimes_{\mathcal O_U}\mathcal G_U\right)^{\vee\vee}
=\mathcal F_U\widehat\otimes \mathcal G_U.
\]
Hence the above equivalence is an equivalence of neutral Tannakian categories.

It remains to prove the claim for essentially finite objects. Since  $q^*:\operatorname{BS}(X,x)\to \operatorname{BS}(U,x)$ is a tensor equivalence, it preserves duals, direct sums, subquotients and tensor powers. In particular, it sends Weil-finite objects to Weil-finite objects and therefore sends essentially finite reflexive sheaves to essentially finite reflexive sheaves. The same argument applied to the quasi-inverse $q_*$ gives the converse implication. Hence $q^*:\operatorname{ER}(X,x)\to \operatorname{ER}(U,x)$ is an equivalence of neutral Tannakian categories. The isomorphisms $\pi^{\mathrm R}(X,x)\simeq \pi^{\mathrm R}(U,x)$ and $\pi^{\mathrm{RN}}(X,x)\simeq \pi^{\mathrm{RN}}(U,x)$ now follow from Tannakian duality.
\end{proof}

\section{The universal torsor}
\label{sez:Unive}

In Nori's theory of the fundamental group scheme, and in its subsequent
generalizations, the objects of the relevant Tannakian categories are vector
bundles. This allows one to construct a universal torsor as a projective limit
of finite, or more generally algebraic, fpqc torsors. In particular, the
structural morphisms of these torsors are flat.

In our setting, the objects of the categories $\operatorname{BS}(X,x)$ and
$\operatorname{ER}(X,x)$ are reflexive sheaves. They are not necessarily
locally free on all of $X$, but they are locally free on a big open subset.
Thus the usual scheme-theoretic torsor identity has to be replaced by its
reflexive analogue.

We first introduce a reflexive analogue of the fiber product, corresponding
to the reflexive tensor product defined above. Then, in
Definition~\ref{defFiniteReflTorsor}, we introduce a more general notion of
torsor that will also apply to schemes over a Dedekind scheme.

From now on, unless otherwise stated, every base scheme $X$ considered below
is assumed to be Noetherian and to satisfy conditions $G_1$ and $S_2$.

\begin{definition}\label{defFiniteReflMorphism}
Let $f:Y\to X$ be an affine morphism, and set $\mathcal A:=f_*\mathcal O_Y$. We say that $f$ is \emph{finite reflexive} if $\mathcal A$ is a coherent $\mathcal O_X$-algebra that is reflexive as an $\mathcal O_X$-module and its locally free locus $L_{\mathcal A}$ is a big open subset of $X$.
\end{definition}

\begin{definition}\label{defFiniteReflFiberProduct}
Let $f:Y\to X$ and $g:Z\to X$ be finite reflexive morphisms, and set $\mathcal A:=f_*\mathcal O_Y$ and $\mathcal B:=g_*\mathcal O_Z$. We define their \emph{reflexive fiber product} over $X$ by
\[
Y\times_X^{\mathrm R}Z
:=
\operatorname{Spec}_X\left(\mathcal A\widehat\otimes_{\mathcal O_X}\mathcal B\right),
\qquad
\mathcal A\widehat\otimes_{\mathcal O_X}\mathcal B
:=
\left(\mathcal A\otimes_{\mathcal O_X}\mathcal B\right)^{\vee\vee}.
\]
\end{definition}

The preceding definition is well defined. Indeed, let $j:U\hookrightarrow X$ be a big open immersion such that $U\subseteq L_{\mathcal A}\cap L_{\mathcal B}$. Then there is a canonical isomorphism
\[
\mathcal A\widehat\otimes_{\mathcal O_X}\mathcal B
\simeq
j_*\left(\mathcal A_U\otimes_{\mathcal O_U}\mathcal B_U\right).
\]
The algebra structure and the unit of $\mathcal A_U\otimes_{\mathcal O_U}\mathcal B_U$ extend uniquely to $\mathcal A\widehat\otimes_{\mathcal O_X}\mathcal B$. The associativity and unit axioms may be checked after restriction to $U$ and therefore hold on $X$. By the full faithfulness of the restriction functor for reflexive sheaves, this algebra structure is independent of the choice of $U$.

\begin{remark}\label{remReflProductOrdinary}
If one of the two sheaves $\mathcal A$ or $\mathcal B$ is locally free, then $\mathcal A\widehat\otimes_{\mathcal O_X}\mathcal B\simeq\mathcal A\otimes_{\mathcal O_X}\mathcal B$. Indeed, if, for example, $\mathcal A$ is locally free, then locally $\mathcal A\otimes_{\mathcal O_X}\mathcal B$ is a finite direct sum of copies of the reflexive sheaf $\mathcal B$, and is therefore reflexive.

In particular, suppose that $X$ is a $k$-scheme and that $G$ is a finite $k$-group scheme. Then $Y\times_X^{\mathrm R}(X\times_kG)\simeq Y\times_kG$. Indeed, the $\mathcal O_X$-algebra corresponding to $X\times_kG$ is $\mathcal O_X\otimes_k k[G]$, which is locally free of finite rank over $\mathcal O_X$.
\end{remark}

\begin{definition}\label{defFiniteReflTorsor}
Let $p:G\to X$ be a finite flat $X$-group scheme. A \emph{reflexive finite $G$-torsor} over $X$ is a finite reflexive morphism $f:Y\to X$, endowed with a right action $\sigma:Y\times_XG\to Y$, such that there exists a big open immersion $U\hookrightarrow X$ for which the restriction $f_U:Y_U:=Y\times_XU\to U$ is a finite fpqc $G_U$-torsor, where $G_U:=G\times_XU$.
\end{definition}

\begin{remark}\label{remFiniteReflTorsorEquivalent}
Under the assumptions on $X$, the previous definition is equivalent to requiring that:
\begin{enumerate}
\item the morphism $f:Y\to X$ is finite reflexive and surjective;
\item the canonical morphism
\[
Y\times_XG\longrightarrow Y\times_X^{\mathrm R}Y,
\qquad
(y,g)\longmapsto (y,yg),
\]
is an isomorphism.
\end{enumerate}

Indeed, if $\mathcal A:=f_*\mathcal O_Y$, then its locally free locus $L_{\mathcal A}$ is a big open subset of $X$. On $L_{\mathcal A}$, the reflexive fiber product coincides with the ordinary fiber product, and the above isomorphism is the usual torsor isomorphism. Conversely, the usual torsor isomorphism on a big open extends uniquely to $X$. Equivalently, setting $\mathcal H:=p_*\mathcal O_G$, the induced morphism of $\mathcal O_X$-algebras
\[
\mathcal A\widehat\otimes_{\mathcal O_X}\mathcal A
\longrightarrow
\mathcal A\otimes_{\mathcal O_X}\mathcal H
\]
is an isomorphism. Notice also that, in Definition~\ref{defFiniteReflTorsor}, surjectivity is automatic: the image of $f$ is closed, since $f$ is finite, and contains the big open subset over which $f$ is an fpqc torsor.
\end{remark}

\begin{remark}\label{remTorsorOverBase}
Let $X$ be an $S$-scheme and let $G_0$ be a finite flat $S$-group scheme. If $G:=G_0\times_SX$, then $Y\times_XG\simeq Y\times_SG_0$, and the isomorphism $Y\times_SG_0\simeq Y\times_X^{\mathrm R}Y$ may correspond to the required isomorphism. This will always be the situation considered in this paper. In particular, for $S=\operatorname{Spec}k$ we have $Y\times_kG_0\simeq Y\times_X^{\mathrm R}Y$.
\end{remark}

\begin{definition}\label{defProReflTorsor}
Let $X$ be an $S$-scheme and let $G=\varprojlim_i G_i$ be a profinite flat $S$-group scheme, written as a projective limit of finite flat $S$-group schemes. A \emph{pro-reflexive $G$-torsor} over $X$ is a projective limit
\[
Y=\varprojlim_i Y_i,
\]
where each $Y_i\to X$ is a finite reflexive $G_i$-torsor and the transition morphisms are compatible with the homomorphisms $G_j\to G_i$ and with the corresponding group actions.
\end{definition}

\begin{remark}\label{remSurjProRef}
Notice that no common big open is required on which all the torsors $Y_i\to X$ become fpqc. Indeed, if $U_i\subseteq X$ is a big open such that $Y_i|_{U_i}\to U_i$ is an fpqc torsor, the intersection $\bigcap_i U_i$ need not be open; even when it is open, it need not be big. Thus a pro-reflexive torsor need not restrict to a profinite fpqc torsor over any fixed big open of $X$. In special situations, however, a common big open may exist. This is the case, for instance, in \S~\ref{sez:Cone}, where every finite reflexive torsor becomes fpqc after removing the vertex.
\end{remark}

\begin{remark}
The structural morphism $Y\to X$ of a pro-reflexive torsor is surjective. Indeed, for every $t\in X$ one has $Y_t\simeq\varprojlim_i(Y_i)_t$, and each $(Y_i)_t$ is nonempty since $Y_i\to X$ is surjective. Equivalently, the coordinate algebra of $Y_t$ is the direct limit of the nonzero unital $k(t)$-algebras corresponding to $(Y_i)_t$, and is therefore nonzero.
\end{remark}

\begin{remark}\label{remReflTors3}
Every finite fpqc $G$-torsor over $X$ is a reflexive finite $G$-torsor. Indeed, assuming $f:Y\to X$ is a finite and flat morphism, then $f_*\mathcal O_Y$ is locally free, hence reflexive, and the usual torsor isomorphism $Y\times_kG\simeq Y\times_XY$ coincides with the reflexive torsor isomorphism $Y\times_kG\simeq Y\times_X^{\mathrm R}Y$. The converse is false in general, as explained in \S~\ref{sez:Cone}.
\end{remark}

Let $\mathcal C\subseteq \operatorname{ER}(X,x)$ be a full Tannakian subcategory, endowed with the restricted fiber functor $\omega_x|_{\mathcal C}$, and set $G_{\mathcal C}:=\operatorname{Aut}^{\otimes}(\omega_x|_{\mathcal C})$. In general, $G_{\mathcal C}$ is profinite. If, for instance, $\mathcal C=\operatorname{ER}(X,\{\mathcal F\},x)$ is the Tannakian subcategory generated by an object $\mathcal F\in\operatorname{ER}(X,x)$, then $G_{\mathcal C}$ is finite and this follows from general facts on tannakian categories. 

\begin{notation}
    Unless explicitly stated otherwise, from now on the word \emph{torsor} will mean \emph{reflexive torsor}.
\end{notation}

\begin{theorem}\label{teoUnivTOrs}
Let $X$ be an integral projective scheme over an
algebraically closed field $k$, satisfying conditions
$G_1$ and $S_2$, and let $x\in X(k)$. Let $\mathcal C\hookrightarrow \operatorname{ER}(X,x)$ be a Tannakian subcategory. Then there exists a profinite $k$-group scheme $G_{\mathcal C}$ such that $\mathcal C\simeq \operatorname{Rep}_k(G_{\mathcal C})$. Moreover, canonically associated with $\mathcal C$ there is a right pro-reflexive $G_{\mathcal C}$-torsor $Y_{\mathcal C}\to X$, together with a distinguished point $y_{\mathcal C}\in (Y_{\mathcal C})_x(k)$.
\end{theorem}

\begin{proof} 
We will start building a functor from the equivalence functor $\omega_{\mathcal{C}}: Rep_k(G)\to \mathcal{C}$ that we compose with the fully faithful functor $i_{\mathcal{C}}:\mathcal{C}\to \operatorname{Qcoh}(X).$ 
Furthermore, we extend
$$\beta_{\mathcal{C}}:=i_{\mathcal{C}}\circ\omega_{\mathcal{C}}:Rep_k(G)\to\operatorname{Qcoh}(X)$$
to non-finite representations of $G$:
$$\beta'_{\mathcal{C}}:Rep'_k(G)\to\operatorname{Qcoh}(X)$$
sending any representation $V$, hence an injective limit of finite ones $V_i$, to $\lim\limits_{\rightarrow i}\beta_{\mathcal{C}}(V_i)$.

Since $G$ is profinite, we may write $G=\lim\limits_{\overleftarrow{i\in I}} G_i$, where each $G_i$ is a finite $k$-group scheme. Let $\mathcal C_i\subseteq\mathcal C$ be the Tannakian subcategory corresponding to $\operatorname{Rep}_k(G_i)$, and let $\beta_i:\operatorname{Rep}_k(G_i)\to\operatorname{Coh}(X)$ be the associated tensor functor. Set
\[
\mathcal A_i:=\beta_i(k[G_i]),\qquad
Y_i:=\operatorname{Spec}_X(\mathcal A_i).
\]
The algebra $\mathcal A_i$ is coherent and reflexive, and the usual torsor identity for the regular representation of $G_i$ induces an isomorphism
\[
\mathcal A_i\widehat\otimes_{\mathcal O_X}\mathcal A_i
\simeq \mathcal A_i\otimes_k k[G_i].
\]
On a suitable big open containing $x$, this is the ordinary torsor identity. Thus, once surjectivity is established, $Y_i\to X$ is a finite reflexive $G_i$-torsor. Taking the limit over the finetly generated Tannakian subcategories $\mathcal{C}_i$, we define $Y_{\mathcal{C}}=\lim\limits_{\overleftarrow{i\in I}}Y_i$. This is well define since the maps between those categories correspond to affine maps between their respective torsors. It remains to construct the distinguished point $y_{\mathcal C}$. Since the Tannakian equivalence is compatible with the fiber functor at $x$, we have canonical isomorphisms $x^*\mathcal A_i\simeq k[G_i]$. The identity element of $G_i$ therefore determines a point $y_i\in(Y_i)_x(k)$. These points are compatible with the transition morphisms, hence define a distinguished point $y_{\mathcal C}:=\lim\limits_{\overleftarrow{i\in I}} y_j\in(Y_{\mathcal C})_x(k)$.
\end{proof}

\begin{definition}\label{defUnivTors2}
For $\mathcal C=\operatorname{ER}(X,x)$, we denote the pro-reflexive torsor of Theorem~\ref{teoUnivTOrs} by
\[
\widehat Y^\mathrm{RN}:=Y_{\operatorname{ER}(X,x)}
\longrightarrow X,
\]
and its distinguished point by $\widehat y^\mathrm{RN}\in\widehat Y^\mathrm{RN}_x(k)$. By construction, $\widehat Y^\mathrm{RN}$ is a projective limit of finite reflexive torsors. We call $\widehat Y^\mathrm{RN}\to X$ the \emph{universal pro-reflexive $\pi^\mathrm{RN}(X,x)$-torsor} of $X$.
\end{definition}

\begin{definition}\label{defNoriTors}
Let $(Y,G,y)$ be a pointed finite reflexive $G$-torsor over $(X,x)$, such that $Y\to X$ is an fpqc $G$-torsor over some big open $U\subseteq X$ containing $x$. We say that $(Y,G,y)$ is \emph{Galois} (or Nori-reduced\footnote{Nori called such torsors \emph{reduced} in the fpqc setting. Since then, several terms have been used, including \emph{strongly connected} and \emph{Nori-reduced}, which have created some confusion. We prefer the term \emph{Galois}, in analogy with the classical étale case, and shall use it throughout.}) if the induced $k$-group scheme morphism $\pi^\mathrm{RN}(X,x)\to G$ is faithfully flat.

Analogously, a pointed pro-reflexive $G$-torsor $(Y,G,y)$ over $(X,x)$ is called \emph{Galois} if the induced morphism $\pi^\mathrm{RN}(X,x)\to G$ is faithfully flat.
\end{definition}

\begin{corollary}\label{corGalois}
Let $\mathcal F\in\operatorname{ER}(X,x)$ and let
$\mathcal C:=\operatorname{BS}(X,\{\mathcal F\},x)
\subseteq\operatorname{ER}(X,x)$
be the Tannakian subcategory generated by $\mathcal F$.
Then its associated group scheme $G_{\mathcal C}$ is finite,
and the pointed finite reflexive $G_{\mathcal C}$-torsor
$(Y_{\mathcal C},G_{\mathcal C},y_{\mathcal C})$
of Theorem~\ref{teoUnivTOrs} is Galois.
\end{corollary}

\begin{proof}
Since $\mathcal F$ is essentially finite, $G_{\mathcal C}$
is finite. Moreover, $\mathcal C$ is a full Tannakian
subcategory of $\operatorname{ER}(X,x)$, closed under
subobjects. Hence Tannakian duality implies that
$\pi^{\mathrm{RN}}(X,x)\to G_{\mathcal C}$ is faithfully
flat.
\end{proof}

\section{Purity over a field revisited}
\label{sezPurityField02}

In this section we focus on finite reflexive torsors in the sense of
Definition~\ref{defFiniteReflTorsor}. We work over a field $k$ and prove
that, if $X$ is an integral Noetherian scheme satisfying $G_1+S_2$,
then the category of pointed finite reflexive torsors over $X$ is
cofiltered (cf. Proposition~\ref{PropNext01}). This allows us to
define the associated reflexive fundamental group scheme for a wider
class of schemes than the one considered so far: $X$ need not be
projective (in particular, it may be affine), and
$\Gamma(X,\mathcal O_X)$ need not equal $k$.
Finally, when $X$ is normal, we establish a purity theorem for
this fundamental group scheme.

Let $X$ be an integral Noetherian scheme over a field $k$, satisfying $G_1+S_2$, and fix $x\in X(k)$. Throughout this section, we consider finite reflexive $G$-torsors $f:Y\to X$, with $G$ a finite $k$-group scheme, equipped with a distinguished point $y\in Y_x(k)$, and such that $f$ is an fpqc torsor over some big open $U\subseteq X$ containing $x$. We call them \emph{pointed finite reflexive torsors over $(X,x)$}.

A morphism between two such torsors $f:Y\to X$ and $f':Y'\to X$, under $G$ and $G'$ respectively and pointed at $y$ and $y'$, consists of a homomorphism of $k$-group schemes $\varphi:G\to G'$ and a $\varphi$-equivariant $X$-morphism $\alpha:Y\to Y'$ such that $\alpha(y)=y'$.

\begin{proposition}\label{PropNext01}
Let $X$ be an integral Noetherian scheme over a field $k$, satisfying
conditions $G_1$ and $S_2$, and let $x\in X(k)$. Then the category of finite
reflexive torsors over $X$, pointed over $x$, is cofiltered.
\end{proposition}

\begin{proof}
The trivial pointed torsor $(X,\{1\},x)$ is a terminal object. A category with a terminal object and pullbacks is cofiltered, hence it is enough to prove that the category admits pullbacks.

The main idea is to restrict a given diagram to a big open subset on which all the reflexive torsors are ordinary finite fpqc torsors, form the usual pullback (cf. \cite[Chapter II, Lemma 1]{Nori82}) there, and then extend it reflexively to $X$.

Consider a diagram
\[
(Y_1,G_1,y_1)\longrightarrow (Y_3,G_3,y_3)
\longleftarrow (Y_2,G_2,y_2)
\]
of pointed finite reflexive torsors. For $i=1,2,3$, let $f_i:Y_i\to X$ and $\mathcal A_i:={f_i}_*\mathcal O_{Y_i}$. By definition, each $L_{\mathcal A_i}$ is a big open subset of $X$ containing $x$. Hence $U:=L_{\mathcal A_1}\cap L_{\mathcal A_2}\cap L_{\mathcal A_3}$ is a big open subset of $X$ containing $x$. Let $j:U\hookrightarrow X$ denote the inclusion.

By Remark~\ref{remFiniteReflTorsorEquivalent}, the restrictions ${Y_i}_U:=Y_i\times_XU\to U$ are finite fpqc $G_i$-torsors. Setting $H:=G_1\times_{G_3}G_2$. Since $k$ is a field, $H$ is a finite $k$-group scheme. The ordinary pullback $P_U:={Y_1}_U\times_{{Y_3}_U}{Y_2}_U$ is a finite fpqc $H$-torsor over $U$, pointed at $p_U:=(y_1,y_2)\in(P_U)_x(k)$.

Let $h_U:P_U\to U$ be its structural morphism, and set $\mathcal B_U:={h_U}_*\mathcal O_{P_U}$. Define $\mathcal B:=j_*\mathcal B_U$ and $P:=\operatorname{Spec}_X(\mathcal B)$. Since $X$ satisfies $G_1$ and $S_2$, restriction to $U$ induces an equivalence between coherent reflexive sheaves on $X$ and on $U$. Therefore $\mathcal B$ is a coherent reflexive $\mathcal O_X$-algebra, and $U\subseteq L_{\mathcal B}$.

The $H$-action on $P_U$ and the usual torsor isomorphism $P_U\times_kH\simeq P_U\times_UP_U$ extend uniquely to $X$. Thus $\mathcal B\widehat\otimes_{\mathcal O_X}\mathcal B\simeq\mathcal B\otimes_k k[H]$, or equivalently,
\[
P\times_kH\simeq P\times_X^{\mathrm R}P.
\]
Hence $P\to X$ is a finite reflexive $H$-torsor. It is surjective because it is finite and its image contains the dense open subset $U$.

The projections from $P_U$ to $(Y_1)_U$ and $(Y_2)_U$ extend uniquely to morphisms $P\to Y_1$ and $P\to Y_2$, and the resulting square commutes over $Y_3$. Moreover, since $x\in U$, the point $p_U$ defines a point $p\in P_x(k)$.

We leave to the reader the verification that $P$ is indeed the fiber product, that is, the categorical pullback. One considers another pointed finite reflexive torsor $(T,K,t)$, together with compatible morphisms to $(Y_1,G_1,y_1)$ and $(Y_2,G_2,y_2)$, and restricts the resulting diagram to a suitable big open subset $W$ on which all the torsors involved are finite fpqc torsors.

Therefore the category is cofiltered.
\end{proof}

\begin{notation}\label{notFiniteReflTorsors}
We denote by $\mathcal I^{\mathrm R}(X,x)$ the cofiltered category of finite reflexive torsors over $X$, pointed over $x$.
\end{notation}

By Proposition~\ref{PropNext01}, the category
$\mathcal I^{\mathrm R}(X,x)$ is cofiltered. We may therefore
consider the projective limits
\[
\pi^\mathrm{RN}(X,x)
:=
\varprojlim_{(Y,G,y)\in\mathcal I^{\mathrm R}(X,x)}G,
\qquad
\widehat Y^\mathrm{RN}
:=
\varprojlim_{(Y,G,y)\in\mathcal I^{\mathrm R}(X,x)}Y.
\]
Since every $G$ is a finite $k$-group scheme,
$\pi^\mathrm{RN}(X,x)$ is a profinite $k$-group scheme.

Moreover, the transition morphisms of the pointed finite
reflexive torsors are compatible with the group homomorphisms
and the corresponding actions. Hence, by
Definition~\ref{defProReflTorsor},
$\widehat Y^\mathrm{RN}\to X$ is a pro-reflexive
$\pi^\mathrm{RN}(X,x)$-torsor, whose structural morphism
is surjective by Remark~\ref{remSurjProRef}.
The compatible distinguished points induce a point
$\widehat y^\mathrm{RN}\in\widehat Y^\mathrm{RN}_x(k)$.
Finally, the canonical projections from $\widehat Y^\mathrm{RN}$
to every pointed finite reflexive torsor express its
universal property.

\begin{definition}\label{DefFGS02}
We call $\pi^\mathrm{RN}(X,x)$ the
\emph{reflexive fundamental group scheme} of $X$ pointed
at $x$, and $\widehat Y^\mathrm{RN}\to X$ its
\emph{universal pro-reflexive torsor}, pointed at
$\widehat y^\mathrm{RN}$.
\end{definition}

\begin{remark}\label{remCompareRNDefinitions}
Under the hypotheses of Definition~\ref{defRN}, the reflexive fundamental
group scheme of Definition~\ref{DefFGS02} is canonically isomorphic to the
Tannakian group scheme associated with $\operatorname{ER}(X,x)$. Thus the two
definitions of
\[
\pi^\mathrm{RN}(X,x)
\]
coincide. Under this identification, the universal $\pi^\mathrm{RN}(X,x)$-torsor of
Definition~\ref{defUnivTors2} coincides with
$
\widehat Y^\mathrm{RN}\longrightarrow X
$
defined above.
\end{remark}
We can define, exactly as in Definition \ref{defNoriTors}, that a pointed reflexive $G$-torsor over $X$ is \emph{Galois} if the induced $k$-group scheme morphism $\pi^R(X,x)\to G$ is faithfully flat, then it will not be difficult to check that the following remark holds:

\begin{remark}\label{remNoriReflTorsor}
A pointed finite reflexive $G$-torsor $Y\to X$ is \emph{Galois} if and only if, for every morphism $Y'\to Y$ of pointed finite reflexive torsors, with structure group $G'$ for $Y'$, the induced homomorphism $G'\to G$ is faithfully flat.
\end{remark}

\begin{remark}\label{remNoriNotFpqc}
The condition in Remark~\ref{remNoriReflTorsor} does not imply that the corresponding morphism $Y'\to Y$ is fpqc, even when $G'\to G$ is faithfully flat. Indeed, consider a non-flat pointed finite reflexive $G'$-torsor $Y'\to X$ and its morphism to the trivial torsor $X\to X$. The induced homomorphism $G'\to\{1\}$ is faithfully flat, whereas $Y'\to X$ is not flat.
\end{remark}

The next result is the reflexive analogue of the corollary on open immersions following \cite[Chapter II, Proposition 6]{Nori82}.

\begin{proposition}\label{PropOpenFF}
Let $X$ be an integral normal Noetherian scheme over a field $k$, let $j:U\hookrightarrow X$ be a nonempty open immersion, and let $x\in U(k)$. Then restriction of torsors induces a faithfully flat homomorphism
\[
\pi^\mathrm{RN}(U,x)\longrightarrow\pi^\mathrm{RN}(X,x).
\]
\end{proposition}

\begin{proof}
It is enough to prove that the restriction to $U$ of every pointed Galois finite reflexive torsor over $X$ is again Galois.

Let $f:Y\to X$ be such a $G$-torsor, pointed at $y\in Y_x(k)$. Consider a pointed finite reflexive $H$-torsor $h:T\to U$, together with a morphism $T\to Y_U$ of pointed torsors, and assume that the induced homomorphism $\varphi:H\to G$ is a closed immersion.

Choose a big open subset $V\subseteq X$ containing $x$ such that $f_V:Y_V\to V$ is an ordinary finite fpqc $G$-torsor. Set $\mathcal C:=h_*\mathcal O_T$ and $W:= V\cap L_{\mathcal C}$.
Then $W$ is a dense open subset of $V$ containing $x$, and over $W$ both torsors are ordinary finite fpqc torsors. In particular, $T_W\to W$ gives a reduction of the structure group of $Y_W\to W$ to $H$.

Since $V$ is normal, Nori's extension result \cite[Proposition 6(A)]{Nori76} applies to the open immersion $W\hookrightarrow V$. Thus the reduction over $W$ extends to a reduction of the structure group of $Y_V\to V$, represented by a finite fpqc $H$-torsor $q_V:Q_V\to V$, together with a compatible morphism $Q_V\to Y_V$.

Let $i:V\hookrightarrow X$ denote the inclusion, and set $\mathcal B_V:={q_V}_*\mathcal O_{Q_V}$, $\mathcal B:=i_*\mathcal B_V$ and $Q:=\operatorname{Spec}_X\mathcal B$. Since $V$ is big in $X$, Theorem~\ref{teoHART} implies that $\mathcal B$ is a coherent reflexive algebra. The $H$-action and the torsor isomorphism extend uniquely to $X$, so that $Q\to X$ is a finite reflexive $H$-torsor. Moreover, the morphism $Q_V\to Y_V$ extends uniquely to an $H$-equivariant morphism $Q\to Y$, and since $x\in W$, the distinguished point of $T$ induces a compatible point of $Q$ over $x$.

Thus we obtain a morphism $Q\to Y$ of pointed finite reflexive torsors, whose induced homomorphism is the closed immersion $H\hookrightarrow G$. Since $Y\to X$ is Galois, Remark~\ref{remNoriReflTorsor} implies that $H\to G$ is faithfully flat, hence an isomorphism.

Therefore $Y_U\to U$ admits no proper reduction of structure group and is Galois. Consequently, the induced homomorphism $\pi^\mathrm{RN}(U,x)\to\pi^\mathrm{RN}(X,x)$ is faithfully flat.
\end{proof}

Proposition~\ref{PropOpenFF} shows that restriction to any nonempty open subset induces a faithfully flat homomorphism of reflexive fundamental group schemes. We now strengthen this result to an isomorphism when the open subset is big, obtaining a purity theorem over an arbitrary field $k$, not necessarily algebraically closed. The proof of this theorem is, however, independent of Proposition~\ref{PropOpenFF}.

\begin{theorem}\label{TeoNext04}
Let $X$ be an integral normal Noetherian scheme over a field $k$, let
$j:U\hookrightarrow X$ be a big open immersion, and fix $x\in U(k)$. Then
restriction induces an equivalence between the categories of finite reflexive
torsors over $X$, pointed over $x$, and finite reflexive torsors over $U$,
pointed over $x$. Consequently, the induced homomorphism
\[
\pi^\mathrm{RN}(U,x)\longrightarrow \pi^\mathrm{RN}(X,x)
\]
is an isomorphism.
\end{theorem}

\begin{proof}
By Proposition~\ref{PropOpenFF}, the induced homomorphism
$\pi^\mathrm{RN}(U,x)\to\pi^\mathrm{RN}(X,x)$ is faithfully flat. We prove that
restriction induces an equivalence between the corresponding categories of
pointed finite reflexive torsors.

Let $(Y_U,G,y)$ be a pointed finite reflexive $G$-torsor over $(U,x)$, and set $\mathcal A_U:=(f_U)_*\mathcal O_{Y_U}$. By
Theorem~\ref{teoHART}, the sheaf $\mathcal A:=j_*\mathcal A_U$ is the unique
coherent reflexive sheaf on $X$ whose restriction to $U$ is isomorphic to
$\mathcal A_U$.

The algebra structure, the $G$-coaction, and the reflexive torsor isomorphism
on $\mathcal A_U$ extend uniquely to $\mathcal A$ by
Theorem~\ref{teoHART}. Thus, setting $Y:=\operatorname{Spec}_X\mathcal A$, we
obtain a right $G$-action on $Y$ and an isomorphism
\[
Y\times_kG\simeq Y\times_X^{\mathrm R}Y.
\]

There exists a big open subset $V\subseteq U$, containing $x$, on which
$f_U$ is an ordinary finite fpqc torsor. Since $U$ is big in $X$ and $V$ is
big in $U$, the open subset $V$ is also big in $X$. Hence
$V\subseteq L_{\mathcal A}$, so $Y\to X$ is a finite reflexive $G$-torsor.

Moreover, $Y\to X$ is surjective: it is finite and its image contains the
dense open subset $U$, hence its image is all of $X$. Since $x\in U$, the point
$y$ also defines a point of $Y_x(k)$.

Thus every pointed finite reflexive torsor over $U$ extends to one over $X$.
By Theorem~\ref{teoHART}, this extension is unique, and every morphism between
such torsors over $U$ extends uniquely to $X$. Therefore restriction is an
equivalence of categories. Passing to the corresponding projective limits
gives
\[
\pi^\mathrm{RN}(U,x)\simeq\pi^\mathrm{RN}(X,x).
\]
\end{proof}

\section{Purity over a Dedekind scheme}
\label{sezPurityDedekind}

In this section we extend the construction of the reflexive fundamental group scheme to schemes over a Dedekind scheme. Under suitable hypotheses, we prove that the category of pointed finite reflexive torsors is cofiltered, and establish a corresponding purity theorem.

The existence of the usual fundamental group scheme for schemes over a
Dedekind scheme was studied in \cite{AEG20,AEG20b}. We briefly recall the
result that will be used below. Let $S$ be a Dedekind scheme and let $X$ be a
connected $S$-scheme, locally of finite type and faithfully flat over $S$,
endowed with a section $x\in X(S)$. The category of pointed finite fpqc
torsors over $X$ is cofiltered whenever one of the following conditions is
satisfied:
\begin{enumerate}
\item $X\to S$ is separated and all its fibers are reduced;
\item $X\to S$ is separated and $X$ is integral and normal.
\end{enumerate}
Although \cite[Theorem~4.2]{AEG20} also treats quasi-finite flat torsors under
additional hypotheses, in the present paper we restrict ourselves to finite
reflexive torsors. This is the natural setting in which the direct-image
algebras remain coherent reflexive sheaves and can therefore be extended
across big open subsets by Theorem~\ref{teoHART}.

We first prove a reflexive analogue of this result. More precisely,
we show that, under suitable hypotheses, the category of finite reflexive
torsors over $X$, pointed over the given section $x$, is cofiltered. The main
idea is to restrict a finite diagram to a big open subset on which all the
reflexive torsors become ordinary finite fpqc torsors, apply the preceding
existence theorem there, and then extend the resulting torsor reflexively to
$X$.

\begin{proposition}\label{PropNext02}
Let $S$ be a connected Dedekind scheme and let $X$ be an integral Noetherian
scheme satisfying conditions $G_1$ and $S_2$. Assume that
$X\to S$ is separated, faithfully flat and locally of finite type, and let
$x\in X(S)$. Suppose moreover that one of the following conditions holds:
\begin{enumerate}
\item for every $s\in S$, the fiber $X_s$ is reduced;
\item $X$ is normal.
\end{enumerate}
Then the category $\mathcal I_S^{\mathrm R}(X,x)$ of pointed finite reflexive
torsors over $X$ is cofiltered.
\end{proposition}
\begin{proof}
The argument is very similar to that of
Proposition~\ref{PropNext01}, so we only point out a couple of relevant differences. As in that
proof, it is enough to consider two morphisms of pointed finite reflexive
torsors
\[
(Y_1,G_1,y_1)\longrightarrow (Y_3,G_3,y_3)
\longleftarrow (Y_2,G_2,y_2)
\]
and construct their fiber product in
$\mathcal I_S^{\mathrm R}(X,x)$.

Choose a common big open subset $U\subseteq X$, containing $x$, over which
all the torsors and morphisms involved are ordinary finite fpqc torsors.
The scheme $U$ still satisfies the assumptions required in
\cite[Théorème~4.2]{AEG20}, as corrected in \cite{AEG20b}.
Indeed, separatedness, local finite type, flatness, normality and
reducedness of the fibers are preserved under restriction to open
subschemes, while faithful flatness follows from the existence of
the section $x:S\to U$.
The cited results therefore provide the fiber product of the
restricted pointed torsors over $U$.
 We stress that this is the categorical fiber product in the category of
pointed torsors and need not coincide with the schematic fiber product.

The resulting torsor and its morphisms extend to $X$ exactly as
in the proof of Proposition~\ref{PropNext01}, yielding the required fiber
product in $\mathcal I_S^{\mathrm R}(X,x)$. 
\end{proof}

Under the assumptions of Proposition~\ref{PropNext02}, the category $\mathcal I_S^{\mathrm R}(X,x)$ is cofiltered. For each object $i$ of this category, let $Y_i\to X$ denote the corresponding pointed finite reflexive $G_i$-torsor, with distinguished point $y_i$. We may therefore consider the projective limits
\[
\pi^\mathrm{RN}(X,x)
:=
\varprojlim_{i\in\mathcal I_S^{\mathrm R}(X,x)}G_i,
\qquad
\widehat Y^\mathrm{RN}
:=
\varprojlim_{i\in\mathcal I_S^{\mathrm R}(X,x)}Y_i.
\]
Since every $G_i$ is a finite flat $S$-group scheme, $\pi^\mathrm{RN}(X,x)$ is a profinite flat $S$-group scheme.

As in the case over a field, $\widehat Y^\mathrm{RN}\to X$ is a pointed pro-reflexive $\pi^\mathrm{RN}(X,x)$-torsor, with distinguished point $\widehat y^\mathrm{RN}\in\widehat Y^\mathrm{RN}_x(S)$.

\begin{definition}\label{DefNext03}
We call $\pi^\mathrm{RN}(X,x)$ the \emph{reflexive fundamental group scheme} of $X$ pointed at $x$, and $\widehat Y^\mathrm{RN}\to X$ its \emph{universal pro-reflexive torsor}, pointed at $\widehat y^\mathrm{RN}$.
\end{definition}

\begin{theorem}\label{TeoNext06}
Let S be a connected Dedekind scheme, let X be a integral normal Noetherian scheme with a point $x\in X(S)$, and let
$j:U\hookrightarrow X$ be a big open immersion such that $x$ factors through
$U$. Assume that $X\to S$ is separated, faithfully flat and locally of finite type. Then restriction induces an equivalence of categories
\[
j^*:\mathcal I_S^{\mathrm R}(X,x)
\xrightarrow{\ \sim\ }
\mathcal I_S^{\mathrm R}(U,x).
\]
Consequently, the induced homomorphism
\[
\pi^\mathrm{RN}(U,x)
\xrightarrow{\ \sim\ }
\pi^\mathrm{RN}(X,x)
\]
is an isomorphism of profinite flat $S$-group schemes.
\end{theorem}

\section{The example of a normal cone}
\label{sez:Cone}

We conclude with a concrete example of a non-trivial torsor on a big open subset of a normal cone whose reflexive extension to the whole cone is guaranteed by Theorem~\ref{teoPURE}. An explicit description of this extension by equations is left for future study.

Let
\[
E:=\operatorname{Proj}
\left(
\frac{\mathbb C[X:Y:Z]}
     {(Y^2Z-X^3-cZ^3)}
\right),
\qquad c\in\mathbb C^\times,
\]
be a smooth elliptic curve, with origin
\[
O=[0:1:0].
\]
We consider the projective cone over $E$,
\[
C:=\operatorname{Proj}
\left(
\frac{\mathbb C[X:Y:Z:W]}
     {(Y^2Z-X^3-cZ^3)}
\right),
\]
whose vertex is
\[
V=[0:0:0:1].
\]

\begin{figure}[H]
        \centering
                \includegraphics[width=10cm]{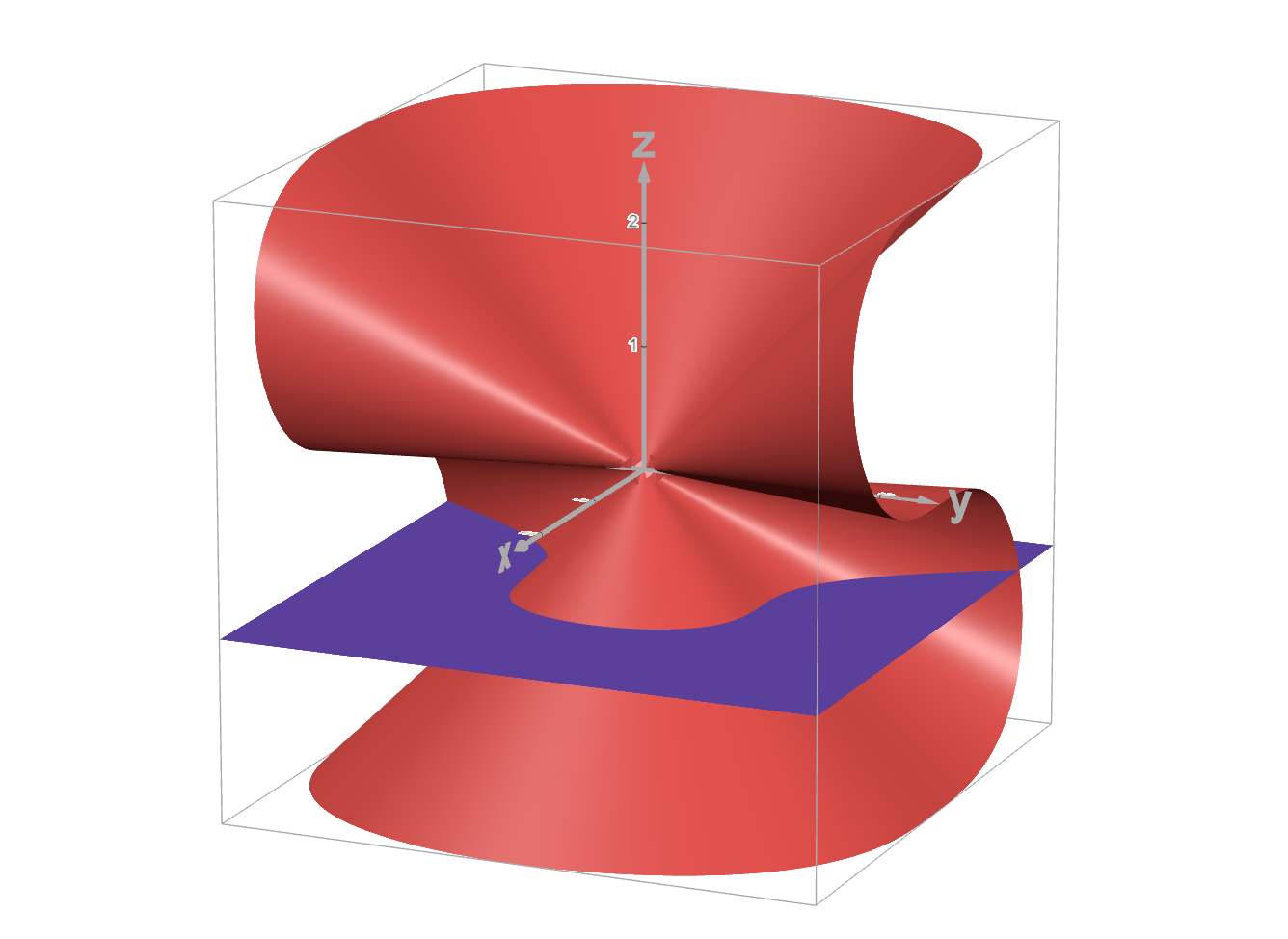}
                \caption{Cone $zy^2-x^3-z^3=0$, $w\neq 0$, real affine trace, showing its elliptic curve directrix.}
    \end{figure}

Set
\[
U:=C\setminus\{V\}.
\]
Since $C$ is a surface, $U$ is a big open subset of $C$.

The topology of $C$ and $U$ is very different. As observed by Polizzi in \cite{P18}, the topological fundamental group of a projective cone is trivial, whereas in the present case
\[
\pi_1^{\mathrm{top}}(U,P)\simeq
\pi_1^{\mathrm{top}}(E,Q)\simeq \mathbb Z\oplus\mathbb Z,
\]
for suitable points $P\in U(\mathbb C)$ and $Q\in E(\mathbb C)$. Hence
\[
\pi_1^{\mathrm{top}}(C,P)=\{1\}.
\]
By the comparison theorem between the topological and the \'etale fundamental groups of complex algebraic varieties, it follows that
\[
\pi_1^{\mathrm{ét}}(C,P)=\{1\},
\qquad
\pi_1^{\mathrm{ét}}(U,P)
\simeq
\widehat{\mathbb Z}^{\,2}
\simeq
\varprojlim_{n}
\left(
\frac{\mathbb Z}{n\mathbb Z}\oplus
\frac{\mathbb Z}{n\mathbb Z}
\right).
\]

Since every finite group scheme over $\mathbb C$ is \'etale, the Nori fundamental group schemes of $C$ and $U$ are the profinite constant group schemes associated with the corresponding \'etale fundamental groups. In particular,
\[
\pi^{\mathrm N}(C,P)\simeq 1_{\mathbb C},
\]
whereas
\[
\pi^{\mathrm N}(U,P)
\simeq
\varprojlim_{n}
\left(
(\mathbb Z/n\mathbb Z)_{\mathbb C}
\times
(\mathbb Z/n\mathbb Z)_{\mathbb C}
\right).
\]
The open surface $U$ is regular. Therefore every reflexive coherent sheaf on $U$ is locally free, and consequently
\[
\pi^{\mathrm{RN}}(U,P)\simeq \pi^{\mathrm N}(U,P).
\]
On the other hand, since $U\subset C$ is big, Theorem~\ref{teoPURE} gives
\[
\pi^{\mathrm{RN}}(C,P)\simeq \pi^{\mathrm{RN}}(U,P).
\]
We thus obtain
\[
\pi^{\mathrm{RN}}(C,P)
\simeq
\pi^{\mathrm N}(U,P)
\simeq
\varprojlim_{n}
\left(
(\mathbb Z/n\mathbb Z)_{\mathbb C}
\times
(\mathbb Z/n\mathbb Z)_{\mathbb C}
\right),
\]
although
\[
\pi^{\mathrm N}(C,P)\simeq 1_{\mathbb C}.
\]

We now build explicitely a fpqc-torsor over $E$: consider the multiplication-by-$2$ morphism
\[
[2]_E:E\longrightarrow E.
\]
Since we work over $\mathbb C$, the group scheme
\[
E[2]:=\ker([2]_E)
\]
is finite \'etale of order $4$, and
\[
E[2]\simeq
(\mathbb Z/2\mathbb Z)_{\mathbb C}
\times
(\mathbb Z/2\mathbb Z)_{\mathbb C}.
\]
More explicitly,
\[
E[2](\mathbb C)
=
\{O\}\cup
\{[\alpha:0:1]\mid \alpha^3=-c\}.
\]
In particular, $[2]_E:E\to E$ is an $E[2]$-torsor, where $E[2]$ acts on $E$ by translations.

As already mentioned, $f$ cannot be extended to an fpqc $E[2]$-torsor over $C$ in the usual fpqc sense. However Theorem~\ref{teoPURE} guarantees that $f$ admits a reflexive extension over $C$ in the sense introduced above (cf. Definition \ref{defFiniteReflTorsor}). Although the torsor over $U$ is explicitly described by the above fiber product, an explicit description by equations of its reflexive extension over $C$ goes beyond the scope of the present article.

\textsc{Lucerne University of Applied Sciences and Arts,
School of Engineering and Architecture,
CH-6048 Horw, Switzerland.}\\
\textit{E-mail address:} marco.antei@hslu.ch\\

\textsc{Freie Universit\"at Berlin, Institut f\"ur Mathematik, Arnimallee 3, D-14195 Berlin,
Germany.}\\
\textit{E-mail address:} jorge112358@outlook.com

\end{document}